\documentclass[12pt]{amsart}
\usepackage[T1]{fontenc}
\usepackage{lmodern}
\usepackage{amsmath,amssymb,amsthm,mathtools}
\usepackage[left=0.94in,right=0.94in,top=0.75in,bottom=0.72in]{geometry}
\usepackage{microtype}
\usepackage{needspace}
\usepackage[hidelinks]{hyperref}
\hypersetup{pdftitle={On the Lin\textendash Zhang Conjecture},pdfauthor={Jiawei Huo and Tin-Yau Tam}}
\allowdisplaybreaks[2]
\newtheorem{theorem}{Theorem}[section]
\newtheorem{corollary}[theorem]{Corollary}
\newtheorem{proposition}[theorem]{Proposition}
\newtheorem{lemma}[theorem]{Lemma}
\theoremstyle{remark}
\newtheorem{remark}[theorem]{Remark}

\DeclareMathOperator{\tr}{tr}
\renewcommand{\Re}{\operatorname{Re}}
\renewcommand{\Im}{\operatorname{Im}}
\title[On the Lin--Zhang conjecture]
{On the Lin--Zhang Conjecture}
\author{Jiawei Huo}
\address{Department of Mathematics and Statistics, University of Nevada, Reno, Reno, NV 89557, USA}
\email{jhuo@unr.edu}
\author{Tin-Yau Tam\textsuperscript{*}}
\address{Department of Mathematics and Statistics, University of Nevada, Reno, Reno, NV 89557, USA}
\email{ttam@unr.edu}
\thanks{\textsuperscript{*}The corresponding author is Tin-Yau Tam,
\href{mailto:ttam@unr.edu}{\texttt{ttam@unr.edu}}.}
\date{December 13, 2026}

\begin{document}
\begin{abstract}
We give a short proof of the Lin--Zhang conjecture on a Harnack-type determinant inequality for weighted families of complex strict contractions and characterize equality. The proof combines a matrix variance identity with Tung's inequality and the convexity underlying Lin's Lewent-type inequality. An exact decomposition of the logarithmic gap yields a variance-corrected two-sided inequality, quantitative refinements with optimal coefficients, and sharp stability estimates.
\end{abstract}
\maketitle
\section{Introduction}
For a complex strict contraction $X\in M_n(\mathbb C)$ (that is, $\|X\|<1$, where $\|\cdot\|$ denotes the operator norm), Tung's Harnack inequality \cite{Tung} states that
\begin{equation}\label{eq:tung}
\prod_{k=1}^n\frac{1-\sigma_k(X)}{1+\sigma_k(X)}
\le \frac{\det(I-X^*X)}{|\det(I-X)|^2}
\le \prod_{k=1}^n\frac{1+\sigma_k(X)}{1-\sigma_k(X)},
\end{equation}
where $\sigma_k(X)$ are the singular values of $X$. Marcus \cite{Marcus} related this inequality to determinant bounds obtained using Weyl's majorization inequalities. Hua \cite{HuaHarnack} also established the equivalent determinant bounds using his earlier determinant inequality \cite{HuaDet}. See the historical discussion in \cite{LinZhang}. Jiang and Lin \cite{JiangLin} and Yang and Zhang \cite{YangZhang} obtained majorization refinements of the one-matrix inequality.

For positive semidefinite strict contractions $Z_i$, Lin and Zhang \cite[Theorem~5]{LinZhang} established two-sided bounds for
\[
\frac{\det(I-(\sum_i w_iZ_i)^2)}{|\det(I-U\sum_i w_iZ_i)|^2},
\]
where $U$ is unitary, in terms of the individual eigenvalues. Their proof uses Fan's eigenvalue majorization and Lewent's inequality, the latter following from the convexity of $f(t)=\log((1+t)/(1-t))$ on $[0,1)$. See \cite[Remark~6]{LinZhang}. Han and Yan \cite{HanYan} subsequently extended several Harnack-type determinantal inequalities, including the positive-operator case of Lin and Zhang, to finite von Neumann algebras.

We use the L\"owner order on Hermitian matrices and write $\|X\|_p=(\tr|X|^p)^{1/p}$ for the Schatten $p$-norm ($p\ge1$), with $\|X\|_F=\|X\|_2$. Throughout, $Z_1,\ldots,Z_m\in M_n(\mathbb C)$ are strict contractions, and $w_i>0$ with $\sum_i w_i=1$. Write
\[
 W=\sum_iw_i Z_i,\qquad S=\sum_iw_i Z_i^*Z_i,\qquad V=S-W^*W.
\]
For a strict contraction $X$, define
\[
 \Phi(X)=\sum_{k=1}^n f(\sigma_k(X))
 =\log\frac{\det(I+|X|)}{\det(I-|X|)},\qquad |X|=(X^*X)^{1/2}.
\]
Set
\[
 R=\frac{\det(I-S)}{|\det(I-W)|^2},\qquad L=\sum_iw_i\Phi(Z_i).
\]
For general strict contractions, Lin and Zhang \cite[Eq.~(14)]{LinZhang} proposed
\begin{equation}\label{eq:original}
 e^{-L}\le R\le e^L.
\end{equation}
They disproved the lower bound and left the upper bound open. Even for scalars, $z_1=-1/2$, $z_2=0$ and $w_1=w_2=1/2$ give $R=14/25<1/\sqrt3=e^{-L}$.

Theorem~\ref{thm:conj} proves the upper bound and characterizes equality. Replacing $S$ by $W^*W$ can only increase $R$ and gives Tung's quotient at $W$. We prove $\Phi(W)\le L$ by a power series argument and explain its relation to Lin's inequality~\cite{LinLewent} in Remark~\ref{rem:Lin}.

Section~3 uses the loss at each step to correct both bounds in \eqref{eq:original} and derive sharp refinements. Section~4 treats stability and the optimal variance bound under spectral restrictions.

\section{Proof of the Lin--Zhang conjecture}
\begin{theorem}[Lin--Zhang conjecture]\label{thm:conj}
Let $Z_1,\ldots,Z_m\in M_n(\mathbb C)$ be strict contractions, and let $w_1,\ldots,w_m>0$ satisfy $\sum_{i=1}^m w_i=1$. With $W$ and $S$ as above,
\begin{equation}\label{eq:conj}
\frac{\det(I-S)}{|\det(I-W)|^2}\le
\prod_{i=1}^m\prod_{k=1}^n\left(\frac{1+\sigma_k(Z_i)}{1-\sigma_k(Z_i)}\right)^{w_i}.
\end{equation}
Equality holds if and only if $Z_1=\cdots=Z_m\succeq0$.
\end{theorem}
\begin{proof}
Expansion gives the matrix variance identity
\begin{equation}\label{eq:variance}
 V=\sum_i w_i(Z_i-W)^*(Z_i-W)\succeq0.
\end{equation}
Thus $V=0$ precisely when $Z_i=W$ for every $i$. Since $\|W\|\le\sum_iw_i\|Z_i\|<1$ and $I-S=\sum_iw_i(I-Z_i^*Z_i)\succ0$, we have
\[
 0\prec I-S\preceq I-W^*W.
\]
We claim that
\begin{equation}\label{eq:chain}
 \frac{\det(I-S)}{|\det(I-W)|^2}
 \le \frac{\det(I-W^*W)}{|\det(I-W)|^2}
 \le e^{\Phi(W)}\le e^L.
\end{equation}

For $0\prec A\preceq B$, we have
$\det B/\det A=\det(I+A^{-1/2}(B-A)A^{-1/2})\ge1$, with equality only if $A=B$. This proves the first inequality in \eqref{eq:chain}, with equality precisely when $V=0$.

The second inequality is Tung's upper bound \eqref{eq:tung} at $W$. To check equality, write $X=U|X|$ with $U$ unitary, extending the polar factor if necessary. By \cite[Theorem~3]{LinZhang}, upper equality in \eqref{eq:tung} implies that $X$ and $|X|$ have the same eigenvalues, counted with multiplicity. The identity
\begin{equation}\label{eq:polar}
 \tr|X|-\Re\tr X=\tfrac12\|(I-U)|X|^{1/2}\|_F^2
\end{equation}
then gives $(I-U)|X|^{1/2}=0$, so $X=|X|$. The converse is immediate.

For the last step, the power series for $f$ converges absolutely on $[0,\|X\|]$ and gives
\begin{equation}\label{eq:phi}
 \Phi(X)=2\sum_{j\ge0}\frac{\|X\|_{2j+1}^{2j+1}}{2j+1}.
\end{equation}
For each $p\ge1$, the triangle inequality and scalar convexity give
\[
 \|W\|_p^p\le\left(\sum_i w_i\|Z_i\|_p\right)^p
 \le\sum_i w_i\|Z_i\|_p^p.
\]
Applying this estimate term by term in \eqref{eq:phi} yields $\Phi(W)\le L$.

Thus equality holds throughout \eqref{eq:chain} exactly when $V=0$ and $W\succeq0$.
\end{proof}

\Needspace{6\baselineskip}
\begin{corollary}
The inequality \eqref{eq:conj} and its equality condition remain valid with $S$ replaced by $\sum_i w_i Z_iZ_i^*$.
\end{corollary}
\begin{proof}
Apply Theorem~\ref{thm:conj} to the adjoints, using $|\det(I-W^*)|=|\det(I-W)|$ and the invariance of singular values under adjoints.
\end{proof}

\begin{remark}\label{rem:Lin}
To obtain $\Phi(W)\le L$ directly from Lin's inequality~\cite{LinLewent}, write $W=U|W|$ with $U$ unitary. Apply that inequality to $U^*Z_i$. Since $\sum_iw_iU^*Z_i=|W|$ and $|U^*Z_i|=|Z_i|$, it gives $e^{\Phi(W)}\le e^L$.
\end{remark}

\section{The logarithmic gap and quantitative refinements}
\subsection*{The three gaps}
The three inequalities in \eqref{eq:chain} contribute to the logarithmic gap
\begin{equation}\label{eq:LR}
 \Delta=L-\log R.
\end{equation}
Define the Jensen gap $J$, the one-matrix Harnack gap $T$ and the normalized variance $Q$ by
\begin{align*}
 J&=L-\Phi(W),\\
 T(X)&=\Phi(X)-\log\frac{\det(I-X^*X)}{|\det(I-X)|^2},\\
 B&=I-W^*W,\qquad Q=B^{-1/2}VB^{-1/2}.
\end{align*}
By \eqref{eq:variance}, $B\succ0$ and $0\preceq Q\prec I$, since $B-V=I-S\succ0$. Thus the determinant gap $D=-\log\det(I-Q)$ is well defined.

\begin{theorem}[Exact logarithmic gap decomposition]\label{thm:decomp}
Under the assumptions of Theorem~\ref{thm:conj},
\begin{equation}\label{eq:decomp}
 \Delta=J+T(W)+D.
\end{equation}
All three terms are nonnegative. Moreover,
\begin{align*}
 J=0 &\iff Z_1=\cdots=Z_m,\\
 T(W)=0 &\iff W\succeq0,\\
 D=0 &\iff Z_1=\cdots=Z_m.
\end{align*}
\end{theorem}
\begin{proof}
The factorization
\begin{equation}\label{eq:factor}
 I-S=B^{1/2}(I-Q)B^{1/2},\qquad \det(I-S)=\det B\det(I-Q)
\end{equation}
shows that $D=\log(\det B/\det(I-S))$. Thus $D$, $T(W)$ and $J$ are the three nonnegative logarithmic gaps in \eqref{eq:chain}. Adding them gives \eqref{eq:decomp}. The cases $D=0$ and $T(W)=0$ follow from the proof of Theorem~\ref{thm:conj}.

For $J$, we use the Clarkson--McCarthy inequality at $p=3$ (see \cite{BourinLee}, Eq.~(1.2) of the preprint). For all $X,Y\in M_n(\mathbb C)$,
\[
 \left\|\frac{X+Y}{2}\right\|_3^3+
 \left\|\frac{X-Y}{2}\right\|_3^3
 \le\frac{\|X\|_3^3+\|Y\|_3^3}{2}.
\]
For $X\ne Y$ the second term on the left is positive. Hence the convex function $X\mapsto\|X\|_3^3$ satisfies the strict midpoint inequality and is therefore strictly convex. It occurs in \eqref{eq:phi} with coefficient $2/3$, and every other summand is convex. Thus $\Phi$ is strictly convex. Since every $w_i$ is positive, $J=0$ exactly when all inputs coincide.
\end{proof}

\Needspace{10\baselineskip}
\begin{corollary}[Variance-corrected two-sided inequality]\label{cor:twosided}
Under the assumptions of Theorem~\ref{thm:conj},
\begin{equation}\label{eq:twosided}
 e^{-L}\det(I-Q)\le R\le e^L\det(I-Q).
\end{equation}
Equality on the left holds exactly when $Z_1=\cdots=Z_m\preceq0$, and equality on the right holds exactly when $Z_1=\cdots=Z_m\succeq0$.
\end{corollary}
\begin{proof}
Combining \eqref{eq:factor} with Tung's inequality at $W$ and $\Phi(W)\le L$ gives
\[
 e^{-L}\le e^{-\Phi(W)}\le \frac{\det(I-W^*W)}{|\det(I-W)|^2}
 =\frac{R}{\det(I-Q)}
 \le e^{\Phi(W)}\le e^L.
\]
Equality at either end requires $J=0$, so all inputs coincide by Theorem~\ref{thm:decomp}. On the right, equality then holds precisely when $W\succeq0$ by Theorem~\ref{thm:conj}.

On the left, equality in Tung's bound is equivalent to $|\det(I-W)|=\det(I+|W|)$. Write $W=U|W|$ with $U$ unitary and choose an orthonormal basis $(e_j)$ with $|W|e_j=s_je_j$. Hadamard's inequality gives
\[
 |\det(I-W)|\le\prod_j\|e_j-s_jUe_j\|
 \le\prod_j(1+s_j)=\det(I+|W|).
\]
Equality forces $Ue_j=-e_j$ for $s_j>0$, hence $W=-|W|$. The converse is immediate.
\end{proof}

In the example in Section~1, $Q=1/15$ and the lower bound is $14/(15\sqrt3)<14/25$.

If $\|Z_i\|\le\rho<1$ for every $i$, we can bound $R$ below using only $L$, $\rho$ and $\tr V$. Since $B-tV\succeq I-S\succeq(1-\rho^2)I$ for $0\le t\le1$, Jacobi's formula gives
\[
 D=\int_0^1\tr((B-tV)^{-1}V)\,dt\le\frac{\tr V}{1-\rho^2}.
\]
Consequently \eqref{eq:twosided} implies $R\ge\exp(-L-\tr V/(1-\rho^2))$.

\subsection*{A series of nonnegative terms}
Applying the logarithmic series to the eigenvalues of a strict contraction $X$ gives
\[
 \log|\det(I-X)|=-\sum_{\ell\ge1}\frac{\Re\tr X^\ell}{\ell}.
\]
By the Schatten--H\"older inequality (see \cite{Bhatia}),
\[
 \Re\tr X^\ell\le |\tr X^\ell|\le\|X^\ell\|_1
 \le\|X\|_\ell^\ell=\tr|X|^\ell.
\]
Since $\det(I-X^*X)=\det(I-|X|)\det(I+|X|)$, we obtain
\begin{equation}\label{eq:T}
 \begin{aligned}
 T(X)&=2\log\frac{|\det(I-X)|}{\det(I-|X|)}
      =2\sum_{\ell\ge1}\frac{d_\ell(X)}{\ell},\\
 d_\ell(X)&=\tr|X|^\ell-\Re\tr X^\ell\ge0.
 \end{aligned}
\end{equation}
The series converges absolutely, as $0\le d_\ell(X)\le 2n\|X\|^\ell$. Together with \eqref{eq:polar}, this gives an independent proof of the upper bound in \eqref{eq:tung} and its equality condition.

Write $\Re X=(X+X^*)/2$ and $\Im X=(X-X^*)/(2i)$. Set
\begin{equation}\label{eq:EFG}
 E=\tr Q,\qquad F=\sum_iw_i(\tr|Z_i|-\Re\tr Z_i),\qquad
 G=\|\Im W\|_F^2.
\end{equation}
By the logarithmic series,
\begin{equation}\label{eq:DE}
 D=\sum_{\ell\ge1}\frac{\tr Q^\ell}{\ell}\ge E=\tr(B^{-1}V)\ge\tr V.
\end{equation}
If $V\ne0$, then $\tr Q^2>0$ and $D>E$. The last step uses $B^{-1}\succeq I$ and $V\succeq0$.

\Needspace{8\baselineskip}
For each positive odd integer $\ell$, set
\[
 A_\ell=\sum_iw_i\tr|Z_i|^\ell-\Re\tr W^\ell.
\]
Combining \eqref{eq:phi}, \eqref{eq:decomp} and \eqref{eq:T} gives the exact expansion
\begin{equation}\label{eq:powergap}
 \Delta=D+2\sum_{\substack{\ell\ge1\\\ell\text{ odd}}}\frac{A_\ell}{\ell}
           +2\sum_{\substack{\ell\ge2\\\ell\text{ even}}}\frac{d_\ell(W)}{\ell}.
\end{equation}
Each term is nonnegative. Indeed, the convexity of the $\ell$th power of the Schatten $\ell$-norm yields
\begin{equation}\label{eq:Al}
 A_\ell=\left(\sum_iw_i\tr|Z_i|^\ell-\tr|W|^\ell\right)+d_\ell(W)\ge0.
\end{equation}
Absolute convergence follows from $\max_i\|Z_i\|<1$. In particular, $A_1=F$.

\begin{lemma}\label{lem:d4}
For every $X\in M_n(\mathbb C)$, define $d_\ell(X)$ as in \eqref{eq:T}. Then
\begin{align}
 d_2(X)&=2\|\Im X\|_F^2,\label{eq:d2}\\
 d_4(X)&=\tfrac12\|X^*X-XX^*\|_F^2+2\|\Im(X^2)\|_F^2.\label{eq:d4}
\end{align}
\end{lemma}
\begin{proof}
Writing $X=H+iK$ with $H=\Re X$ and $K=\Im X$, we have
$\tr|X|^2=\tr H^2+\tr K^2$ and $\Re\tr X^2=\tr H^2-\tr K^2$, proving \eqref{eq:d2}. For the fourth-order identity, write
\[
 d_4(X)=(\tr|X|^4-\|X^2\|_F^2)+d_2(X^2).
\]
By cyclicity of trace, $\|X^2\|_F^2=\tr((X^*X)(XX^*))$ and $\tr((XX^*)^2)=\tr((X^*X)^2)$. Hence the expression in parentheses is $\tfrac12\|X^*X-XX^*\|_F^2$. Applying \eqref{eq:d2} to $X^2$ completes the proof.
\end{proof}

\subsection*{A sharp quantitative bound}
\begin{theorem}\label{thm:main}
Under the assumptions of Theorem~\ref{thm:conj},
\begin{equation}\label{eq:main}
 \Delta\ge D+2F+2G\ge E+2F+2G.
\end{equation}
Equality in either lower bound for $\Delta$ holds exactly when $Z_1=\cdots=Z_m\succeq0$. The equality $D=E$ holds exactly when all inputs coincide. For each fixed dimension $n$, number of inputs $m\ge2$ and choice of positive weights, none of the coefficients $1,2,2$ in $\Delta\ge E+2F+2G$ can be increased with the other two fixed. For $m=1$, $E=0$ identically and the two remaining coefficients are still optimal. In particular,
\begin{equation}\label{eq:upper}
 R\le e^L\det(I-Q)e^{-2F-2G},
\end{equation}
where the factor $\det(I-Q)$ can be replaced by $(1-E/n)^n$ or by $e^{-E}$.
\end{theorem}

\begin{proof}[Proof of the bounds and equality conditions]
Since $A_1=F$ and $d_2(W)=2G$, retaining the first two terms by degree in \eqref{eq:powergap} gives $\Delta\ge D+2F+2G$. By \eqref{eq:DE}, $D\ge E$, with equality exactly when $V=0$. If $q_k$ are the eigenvalues of $Q$, then $E=\sum_k q_k<n$, and the arithmetic--geometric mean inequality gives
\[
 \det(I-Q)=\prod_k(1-q_k)\le(1-E/n)^n\le e^{-E}.
\]
Equality in these two factor comparisons occurs precisely when $Q=(E/n)I$ and $E=0$, respectively. Exponentiating the first bound in \eqref{eq:main} gives \eqref{eq:upper}.

Equality in either bound for $\Delta$ forces $A_3=d_4(W)=0$ by \eqref{eq:powergap}. By \eqref{eq:Al} and strict convexity of $X\mapsto\|X\|_3^3$, all $Z_i=W$ and $d_3(W)=0$. By \eqref{eq:d4}, $W$ is normal. Each eigenvalue $\lambda$ contributes a nonnegative term to both $d_3(W)$ and $d_4(W)$, so $\lambda^3=|\lambda|^3$ and $\lambda^4=|\lambda|^4$. Dividing for $\lambda\ne0$ gives $\lambda=|\lambda|$. Thus $W\succeq0$. Conversely, common positive semidefinite inputs make all gaps vanish.
\end{proof}

\Needspace{9\baselineskip}
\begin{proof}[Proof of coefficientwise optimality]
Fix the dimension $n$, the number $m\ge2$ of inputs and the positive weights. Choose real numbers $b_i$ such that
$\sum_iw_ib_i=0$ and $\nu:=\sum_iw_ib_i^2>0$. All limits below are as $t\downarrow0$.
Set $Z_i=(t+t^2b_i)I$. For sufficiently small $t$, these are positive definite strict contractions, and
\[
 W=tI,\qquad V=\nu t^4I,\qquad E=\frac{n\nu t^4}{1-t^2},\qquad F=G=0.
\]
For $f(s)=\log((1+s)/(1-s))$, Taylor's theorem at $t$ gives $J=n(\sum_iw_if(t+t^2b_i)-f(t))=O(t^5)$, since the linear terms cancel and $f''(s)=O(t)$ on the relevant interval. Also $T(W)=0$ and
\[
 D=-n\log\left(1-\frac{\nu t^4}{1-t^2}\right)
 =n\nu t^4+O(t^6).
\]
Consequently $\Delta=n\nu t^4+O(t^5)$, so $\Delta/E\to1$.

For the coefficient of $F$, take $Z_i=-tI$ for every $i$. Then
$E=G=0$, $F=2nt$, and $\Delta=2nf(t)$, giving $\Delta/F\to2$.
For the coefficient of $G$, take $Z_i=itI$ for every $i$. Then
\[
 E=0,\qquad F=nt,\qquad G=nt^2,\qquad
 \Delta=n\left(f(t)+\log\frac{1+t^2}{1-t^2}\right).
\]
Since $\Delta=2nt+2nt^2+O(t^3)$, we have $(\Delta-2F)/G\to2$.
The last two examples also apply when $m=1$.
\end{proof}

\noindent
For $0<t<1$, take $z_1=t$, $z_2=-t$ with weights $1/2$. Then $W=0$,
$E=t^2$, $F=t$, $G=0$, and $\Delta=-2\log(1-t)$.
The estimate $\Delta\ge E+2F+2G=2t+t^2$ captures both the linear and quadratic terms.
For comparison, the weaker estimate $\Delta\ge E+2(\tr|W|-\Re\tr W)$, obtained from \eqref{eq:main} by the trace-norm triangle inequality and $G\ge0$, gives only $t^2$.

\subsection*{A fourth-order refinement}
\begin{proposition}[Fourth-order refinement]\label{prop:nonnormal}
Under the assumptions of Theorem~\ref{thm:conj}, with $A_3=\sum_iw_i\tr|Z_i|^3-\Re\tr W^3$, we have
\begin{equation}\label{eq:fourth}
 \begin{aligned}
 \Delta\ge {}&D+2F+2G+\tfrac23 A_3\\
 &+\tfrac14\|W^*W-WW^*\|_F^2+\|\Im(W^2)\|_F^2.
 \end{aligned}
\end{equation}
The coefficients $2/3$, $1/4$ and $1$ of the last three terms in \eqref{eq:fourth} are coefficientwise optimal (for the self-commutator, assume $n\ge2$). In addition,
\[
 \|W^*W-WW^*\|_F\le\sqrt{\tfrac83\,\Delta}.
\]
\end{proposition}
\begin{proof}
Retaining the terms of degree at most four in \eqref{eq:powergap} and applying \eqref{eq:d4} gives \eqref{eq:fourth}. Put $H=\Re W$, $K=\Im W$ and $C=\|W^*W-WW^*\|_F$. Since $\|H\|\le\|W\|<1$,
\[
 C=2\|HK-KH\|_F\le4\|H\|\|K\|_F\le4\sqrt G.
\]
Keeping both $2G$ and $C^2/4$ in \eqref{eq:fourth} gives $\Delta\ge 2G+C^2/4\ge3C^2/8$.

To prove coefficientwise optimality in \eqref{eq:fourth}, set $Z_i=tX_i$ for fixed matrices $X_i$ and let $t\downarrow0$. The omitted terms are $O(t^5)$, since $A_\ell$ and $d_\ell(W)$ are bounded by $2n(t\max_i\|X_i\|)^\ell$.

Consider three families in which all $X_i$ equal the same matrix. Choosing $-I$, the matrix unit $E_{12}$, and $e^{i\pi/4}I$ gives, respectively,
\[
 A_3=2nt^3,\qquad
 \|W^*W-WW^*\|_F^2=2t^4,\qquad
 \|\Im(W^2)\|_F^2=nt^4.
\]
Increasing any one coefficient while keeping the others fixed would therefore increase the right-hand side by more than the remainder for sufficiently small $t$.
\end{proof}

\Needspace{14\baselineskip}
\section{Stability and spectral restrictions}

\begin{theorem}[Distance to the equality set]\label{cor:distance}
Let $P=|W|$, $H=\Re W$ and $K=\Im W$. For a Hermitian matrix $H$, let $H_+=(|H|+H)/2$ and $H_-=(|H|-H)/2$ be its positive and negative parts, respectively. Define the squared weighted Frobenius distance to the equality set by
\[
 d_w^2=\inf_{0\preceq A\prec I}\sum_iw_i\|Z_i-A\|_F^2.
\]
Then
\begin{equation}\label{eq:distance}
 \Delta\ge\sum_iw_i\|Z_i-P\|_F^2\ge d_w^2
 =\tr V+\|W-(\Re W)_+\|_F^2.
\end{equation}
The infimum is attained uniquely at $A=H_+$, and
\[
 d_w^2=\tr V+\|H_-\|_F^2+\|K\|_F^2.
\]
For each fixed dimension $n$, number of inputs $m\ge2$, and choice of positive weights, the coefficient $1$ is best possible in both lower bounds for $\Delta$. Equality in either bound holds precisely for common positive semidefinite inputs. Equality in the comparison $\sum_iw_i\|Z_i-P\|_F^2\ge d_w^2$ holds if and only if $W\succeq0$.
\end{theorem}
\begin{proof}
Put $F_W=\tr P-\Re\tr W$. The trace-norm triangle inequality gives
$F\ge F_W$. For a polar decomposition $W=UP$ with $U$ unitary,
\[
 2F_W=\|(U-I)P^{1/2}\|_F^2,\qquad
 \|W-P\|_F^2\le\|P\|\,2F_W\le2F_W.
\]
Equations~\eqref{eq:main} and~\eqref{eq:DE}, together with the identity
\[
 \sum_iw_i\|Z_i-A\|_F^2=\tr V+\|W-A\|_F^2,
\]
prove the inequalities in~\eqref{eq:distance}, since $P$ is an admissible choice of $A$. For Hermitian $A$, the decomposition $W=H+iK$ gives
$\|W-A\|_F^2=\|H-A\|_F^2+\|K\|_F^2$. In an eigenbasis of $H$ with eigenvalues $h_j$, write $A=(a_{jk})$. Then
\[
 \|H-A\|_F^2=\sum_j(h_j-a_{jj})^2+\sum_{j\ne k}|a_{jk}|^2.
\]
For $A\succeq0$, each $a_{jj}\ge0$. The unique minimum is attained by taking $a_{jj}=\max(h_j,0)$ and $a_{jk}=0$ for $j\ne k$. This gives $A=H_+$, which is admissible because $\|H_+\|\le\|H\|\le\|W\|<1$. The squared distance from $H$ to the positive semidefinite cone is $\|H_-\|_F^2$, giving both distance formulas.

If $V\ne0$, then $D>E\ge\tr V$. If $W\ne P$, then $F_W>0$ and $\|W-P\|_F^2<2F_W$. Either makes the first bound for $\Delta$ strict. Conversely, common positive semidefinite inputs give equality. Equality in the intermediate distance comparison requires $P=H_+$ by uniqueness. In that case,
\[
 \|P\|_F^2=\|W\|_F^2=\|H_+\|_F^2+\|H_-\|_F^2+\|K\|_F^2
\]
forces $H_-=K=0$, hence $W\succeq0$. Conversely, if $W\succeq0$ then $P=H_+=W$. The first sharpness family in the proof of Theorem~\ref{thm:main} has $P=H_+=W$ and both squared distances equal to $n\nu t^4$, while $\Delta/(n\nu t^4)\to1$. This proves optimality.
\end{proof}

Thus $\Delta\le\varepsilon$ implies $\|Z_i-|W|\|_F\le\sqrt{\varepsilon/w_i}$ for every $i$.

When $m=1$, the bound for $d_w^2$ improves. Indeed, $\tr|H|\le\tr|W|$ by the trace-norm triangle inequality, so $F\ge\tr|H|-\tr H=2\tr H_-$. Since $\|H_-\|<1$, \eqref{eq:main} yields
\[
 \Delta\ge 2F+2G\ge4\|H_-\|_F^2+2\|K\|_F^2\ge2d_w^2.
\]

\Needspace{12\baselineskip}
\begin{remark}
By \eqref{eq:polar}, for a strict contraction $X\ne0$,
\[
 h(X):=\frac{\|X-|X|\|_F^2}{\|X\|}\le2(\tr|X|-\Re\tr X).
\]
Set $h(0)=0$. Since $\tr|W|-\Re\tr W\le F$ by the trace-norm triangle inequality, \eqref{eq:main} gives
\[
 \Delta\ge D+2G+\max\left\{h(W),\sum_iw_i h(Z_i)\right\}.
\]
In particular, if $\|Z_i\|\le\rho<1$ for all $i$, with $\rho>0$, then
\[
 \Delta\ge D+2G+\frac1\rho\sum_iw_i\|Z_i-|Z_i|\|_F^2.
\]
In both bounds, $D$ may be replaced by $E$ or $\tr V$.
\end{remark}

\begin{proposition}[Optimal variance coefficient]\label{prop:floor}
Suppose $aI\preceq Z_i\preceq\rho I$ for fixed $0\le a<\rho<1$. Then
\begin{equation}\label{eq:floor}
 \begin{aligned}
 \Delta&\ge D+\frac{2a}{(1-a^2)^2}\tr V
 \ge c(a)\sum_iw_i\|Z_i-W\|_F^2,\\
 c(a)&=\frac1{1-a^2}+\frac{2a}{(1-a^2)^2}.
 \end{aligned}
\end{equation}
For each fixed $a,\rho$, dimension $n$, number of inputs $m\ge2$, and choice of positive weights, $c(a)$ is best possible. Equality in the final bound for $\Delta$ holds
if and only if all $Z_i$ coincide.
\end{proposition}
\begin{proof}
Let $f(t)=\log((1+t)/(1-t))$ and $\eta=2a/(1-a^2)^2$.
Since $f''(t)=4t/(1-t^2)^2\ge2\eta$ on $[a,\rho]$,
$g(t)=f(t)-\eta t^2$ is convex there. We have $aI\preceq W\preceq\rho I$. For an orthonormal eigenbasis $u_j$ of $W$, scalar Jensen's inequality first applies to the weighted average of the numbers $\langle u_j,Z_i u_j\rangle$ and then to the spectral measure of each $Z_i$ at $u_j$. Thus
\[
\begin{aligned}
 \tr g(W)=\sum_jg\left(\sum_iw_i\langle u_j,Z_i u_j\rangle\right)
 &\le\sum_{i,j}w_i g(\langle u_j,Z_i u_j\rangle)\\
 &\le\sum_{i,j}w_i\langle u_j,g(Z_i)u_j\rangle
 =\sum_iw_i\tr g(Z_i).
\end{aligned}
\]
Since the inputs and their average are positive semidefinite, $\Phi(Z_i)=\tr f(Z_i)$ and $\Phi(W)=\tr f(W)$. Substituting the definition of $g$ gives $J\ge\eta(\sum_iw_i\tr Z_i^2-\tr W^2)=\eta\tr V$. Also $T(W)=0$ and
$(I-W^2)^{-1}\succeq(1-a^2)^{-1}I$, so
$E\ge(1-a^2)^{-1}\tr V$. Now~\eqref{eq:decomp} and~\eqref{eq:DE}
give~\eqref{eq:floor}, with strictness if $V\ne0$.
For optimality with fixed $n$, $m\ge2$, and weights, choose nonnegative real numbers $b_i$ that are not all equal. Write $\mu=\sum_iw_i b_i$ and $\nu=\sum_iw_i(b_i-\mu)^2>0$. Take $Z_i=(a+tb_i)I$ for sufficiently small $t>0$, so that the inputs have spectra in $[a,\rho]$. Then $W=(a+t\mu)I$ and $V=\nu t^2 I$. Taylor expansion at $a$ gives
\[
 J=\tfrac12 n\nu f''(a)t^2+O(t^3),\qquad
 D=-n\log\left(1-\frac{\nu t^2}{1-(a+t\mu)^2}\right).
\]
Since $T(W)=0$, we obtain $\Delta/\tr V=(J+D)/(n\nu t^2)\to \tfrac12 f''(a)+(1-a^2)^{-1}=c(a)$. This also applies at $a=0$, where $c(0)=1$. For $m=1$, the variance vanishes identically.
\end{proof}

\bigskip
\begingroup
\noindent\textbf{AI Disclosure.} 
The authors used OpenAI's ChatGPT to explore proof strategies, develop and check mathematical arguments, test examples, and refine the exposition. The authors independently verified all mathematical arguments and results and take full responsibility for the accuracy, originality, and integrity of the manuscript.

\par\endgroup

\Needspace{16\baselineskip}

\end{document}